\documentclass[journal]{IEEEtran}
\usepackage{amsmath}
\usepackage{newtxtext}
\usepackage[varg]{newtxmath}
\usepackage{mathtools}
\usepackage{bm}
\usepackage{graphicx}
\usepackage{cite}
\usepackage{booktabs}
\usepackage[caption=false,font=footnotesize]{subfig}
\usepackage{algorithm}
\usepackage{algpseudocode}

\newtheorem{thm}{Theorem}

\begin{document}

\title{\fontsize{20}{24}\selectfont Hybrid Physics-Informed Neural Networks for Learning the Generating Function in Optimal Control}   

\author{Jiro~Takada, Kenji~Fujimoto, and Ichiro~Maruta%
\thanks{J. Takada is with the Graduate School of Engineering, The University of Tokyo, Tokyo 113-8656, Japan (e-mail: takada-jiro@g.ecc.u-tokyo.ac.jp).}%
\thanks{K. Fujimoto and I. Maruta are with the Department of Aeronautics and
Astronautics, Graduate School of Engineering, Kyoto University, Kyoto 615-8540,
Japan (e-mail: fujimoto@kuaero.kyoto-u.ac.jp).}}

\maketitle

\begin{abstract}
This paper proposes a method for learning the generating function of optimal control problems within the framework of hybrid physics-informed neural networks (Hybrid PINNs).
The generating function is a function of the current state, the target state, and the time-to-go; once it is obtained, the optimal feedback control can be computed instantly for any target state without retraining.
However, since the input dimension is about twice the state dimension, it is difficult to cover the input space with optimal trajectory data alone.
Moreover, since the Hamilton--Jacobi equation (HJE) contains no derivative with respect to the target state, the HJE residual alone cannot determine the dependence on the target state.
The proposed method therefore integrates supervised learning based on optimal trajectory data with unsupervised learning based on the HJE residual so that each compensates for the other.
In comparisons with supervised learning using the same number of optimal trajectories on three examples---a linear-quadratic (LQ) problem, a pendulum with air drag, and nonlinear relative motion about a circular orbit---the proposed method reduced the terminal error by factors of 6--17 in the LQ problem and 1.2--1.8 in the two nonlinear examples.
After training, each control input is computed in less than 100\,$\mu$s, which is less than 1/4000 of the time required to solve the two-point boundary value problem (TPBVP) for each boundary condition.
\end{abstract}

\begin{IEEEkeywords}
Optimal control, generating function, Hamilton--Jacobi equation, physics-informed neural networks
\end{IEEEkeywords}

\section{Introduction}

An optimal control problem is to find a control input that minimizes (or maximizes) a given performance index for a dynamical system.
The indirect method, one of its numerical solution approaches, formulates the necessary conditions for optimality as a two-point boundary value problem (TPBVP)\cite{rao2009survey}.
A representative numerical method for TPBVPs is the shooting method\cite{keller2018numerical}.
However, this method requires an accurate initial guess of the solution.
Moreover, since the TPBVP must be solved separately for each boundary condition, the computational cost is high, which limits its application to real-time control.

In this paper, we focus on solution methods for the TPBVP based on Hamilton--Jacobi theory.
In this theory, two functions provide the optimal feedback law: the value function and the generating function.
The value function is the solution of the Hamilton--Jacobi--Bellman (HJB) equation and, letting $n$ denote the state dimension, is a function of $n+1$ variables, namely the state and time.
Since the value function is defined for a fixed target state, it must be recomputed whenever the target state changes.
In contrast, the generating function\cite{Goldstein1950} is a solution of the Hamilton--Jacobi equation (HJE) and is a function of $2n+1$ variables: the current state, the target state, and the time-to-go\cite{1383682,guibout2004solving,park2006determination}.
Because the generating function includes the target state as an argument, once it is obtained, it provides the optimal trajectory and the feedback law for any target state, including the case where the target state is changed during control, without re-solving the TPBVP.
For nonlinear systems, however, it is difficult to obtain the generating function analytically, and approximate methods based on Taylor series expansion\cite{Lukes69,1383682,guibout2004solving,park2006determination,7402702,hao2012approximate} tend to lose accuracy in regions of strong nonlinearity.

To represent strong nonlinearity without relying on Taylor series expansion, neural networks have recently been used to approximate the solutions of Hamilton--Jacobi-type partial differential equations\cite{weinan2021algorithms}.
For the value function, methods have been proposed that learn from optimal trajectory data obtained by solving TPBVPs\cite{9147270,9241854}, that minimize the residual of the HJB equation using physics-informed neural networks (PINNs)\cite{RAISSI2019686,fotiadis2023physics}, and that combine both\cite{iike,zhang2022approximating}, the latter of which is referred to as Hybrid PINNs.
Other approaches, such as X-TFC\cite{schiassi2022physics}, use PINNs directly as TPBVP solvers; however, all of these methods address problems with a fixed target state.
In contrast, few studies have learned the generating function of optimal control problems with neural networks.
Lee proposed a method that learns the generating function from optimal trajectory data generated for various boundary conditions and improved the sample efficiency by exploiting the symmetry of the system\cite{lee2023g}.
This learning, however, relies only on optimal trajectory data.

Learning the generating function is more difficult than learning the value function.
Although the generating function yields optimal trajectories for infinitely many combinations of boundary conditions, keeping the terminal error small for most of them requires covering a $(2n+1)$-dimensional input space, which is larger than the $(n+1)$-dimensional input space of the value function.
Achieving this with optimal trajectory data alone requires solving TPBVPs for a large number of boundary conditions, and terminal errors arise outside the data distribution.
On the other hand, the generating function cannot be learned from the HJE residual alone either, because the HJE of the generating function contains no derivative with respect to the target state, and hence the residual alone does not determine the dependence on the target state.

We therefore propose a method that applies the Hybrid PINNs framework to learning the generating function, integrating supervised learning based on optimal trajectory data with unsupervised learning based on the HJE residual.
To the best of our knowledge, Hybrid PINNs have not previously been applied to learning the generating function.
The HJE residual makes the generating function consistent with the physical law in regions without data, while the trajectory data provide the dependence on the target state that the HJE leaves undetermined; thus, the two complement each other.
We apply the proposed method to a linear-quadratic (LQ) problem and two nonlinear problems, namely a pendulum with air drag and relative motion about a circular orbit, and compare it with supervised learning using the same number of optimal trajectories in terms of the closed-loop terminal error.
We show that the proposed method reduces the terminal error by factors of 6--17 in the LQ problem and 1.2--1.8 in the two nonlinear examples, and that the improvement is larger when fewer optimal trajectories are available.

\section{Preliminaries}
This section reviews continuous-time Hamiltonian systems\cite{park2006determination}, generating functions\cite{guibout2004solving}, and optimal control using generating functions.

Consider the time-invariant dynamical system
\begin{equation}
    \dot{x} = f(x, u),
\end{equation}
where $x(t) \in \mathbb{R}^n$ is the state, $u(t) \in \mathbb{R}^m$ is the control input, and $f$ is a smooth function.
We seek the input $u^*$ that minimizes the cost function
\begin{equation}
    J(u) \coloneqq \int_{t_0}^{t_\mathrm{f}} L(x, u) \, \mathrm{d}t \label{eq:cost}
\end{equation}
subject to the boundary conditions $x(t_0) = x_0$ and $x(t_\mathrm{f}) = x_\mathrm{f}$, where $L$ is a continuously differentiable scalar function.

\subsection{Continuous-Time Hamiltonian System}
Introducing the costate $\lambda \in \mathbb{R}^n$, we define the pre-Hamiltonian as
\begin{equation}
    \overline{H}(x, \lambda, u) \coloneqq L(x,u) + \lambda^{\mathrm{T}} f(x,u). \label{eq:preham}
\end{equation}
By Pontryagin's minimum principle, the optimal control input is given by $u^*(x,\lambda) = \arg\min_u \overline{H}(x,\lambda,u)$.
Defining the Hamiltonian as $H(x,\lambda) \coloneqq \overline{H}(x,\lambda,u^*(x,\lambda))$, the necessary conditions for optimality are given by the canonical equations
\begin{equation}
    \dot{x} = H_{\lambda}^{\mathrm{T}}(x,\lambda), \quad
    \dot{\lambda} = - H_x^{\mathrm{T}}(x,\lambda). \label{eq:hami}
\end{equation}
Hence, the optimal control problem can be treated as a TPBVP in which the canonical equations \eqref{eq:hami} are solved under the boundary conditions.
The input $u^*(x,\lambda)$ can also be used as an optimal feedback control law, in which case the costate $\lambda$ must be obtained online at each time and state.
In this paper, we obtain it using the generating function.

\subsection{Generating Function}
In the flow of the canonical equations \eqref{eq:hami}, the map from the current state and costate $(x(t), \lambda(t))$ to the terminal state and costate $(x_\mathrm{f}, \lambda_\mathrm{f})$ is a canonical transformation, and various types of generating functions exist depending on the choice of independent variables\cite{Goldstein1950}.
In this paper, we use the generating function $S(x, x_\mathrm{f}, \tau)$, whose variables are the current state $x$, the terminal state $x_\mathrm{f}$, and the time-to-go $\tau = t_\mathrm{f} - t$.

\begin{thm}
The generating function $S$ satisfies the following HJE\cite{park2006determination,Goldstein1950}:
\begin{equation}
    -\frac{\partial S}{\partial \tau} + H\Bigl(x,\frac{\partial S}{\partial x}^{\mathrm{T}}\Bigr) = 0. \label{eq:hje}
\end{equation}
The current and terminal costates are then given by
\begin{equation}
    \lambda = \frac{\partial S}{\partial x}^{\mathrm{T}}, \qquad
    \lambda_\mathrm{f} = -\frac{\partial S}{\partial x_\mathrm{f}}^{\mathrm{T}}. \label{eq:genfun}
\end{equation}
\end{thm}

\begin{thm}
Along an optimal trajectory, $\mathrm{d}S/\mathrm{d}t = \lambda^{\mathrm{T}}\dot{x} - H = -L$ holds.
Hence, with $S(x_\mathrm{f},x_\mathrm{f},0)=0$, the value of the generating function equals the remaining cost of the optimal trajectory\cite{park2006determination,Goldstein1950}:
\begin{equation}
    S(x(t),x_\mathrm{f},t_\mathrm{f}-t) = \int_{t}^{t_\mathrm{f}} L(x,u^*) \, \mathrm{d}s. \label{eq:Svalue}
\end{equation}
\end{thm}

\subsection{Optimal Control Using the Generating Function}
From \eqref{eq:genfun}, the optimal feedback control law is given by
\begin{equation}
    u^*(t) = u^*\Bigl(x, \frac{\partial S}{\partial x}^{\mathrm{T}}(x, x_\mathrm{f}, t_\mathrm{f}-t)\Bigr). \label{eq:feedback}
\end{equation}
Therefore, once the generating function is obtained in advance, the optimal control input can be computed immediately for any state, target state, and time-to-go.

\section{Learning the Generating Function}
In this section, we represent the generating function by a neural network $S_{\mathrm{nn}}(x, x_\mathrm{f}, \tau)$ and train it by combining a loss $\mathcal{L}_1$ based on trajectory data with a loss $\mathcal{L}_2$ based on the HJE residual.
The partial derivatives of $S_{\mathrm{nn}}$ with respect to its inputs are computed by differentiating the network with respect to its inputs.

\subsection{Data-Driven Supervised Learning}
Initial states $x_0$ and terminal states $x_\mathrm{f}$ are sampled uniformly from the domains $X_0$ and $X_\mathrm{f}$, and optimal trajectories are generated by solving the TPBVP with MATLAB's bvp4c.
$K$ time instants are taken from each trajectory to obtain the data $\{x_{i,j}, x_{\mathrm{f},j}, \tau_{i,j}, \lambda_{i,j}, \lambda_{\mathrm{f},j}, S_{i,j}\}$, where $j = 1,\dots,M$ is the trajectory index, $i = 1,\dots,K$ is the index of the point on the trajectory, and $S_{i,j}$ is the remaining cost in \eqref{eq:Svalue}.
Collecting these data into the dataset $\mathcal{D}_1$ and letting $\xi_{i,j} = (x_{i,j}, x_{\mathrm{f},j}, \tau_{i,j})$, we minimize the loss
\begin{align}
    \mathcal{L}_1 &= \frac{1}{| \mathcal{D}_1 |} \sum_{\mathcal{D}_1} \Bigl\{ \bigl(S_{i,j} - S_{\mathrm{nn}}(\xi_{i,j})\bigr)^2 \nonumber \\
    &\quad + c_1 \Bigl\|\lambda_{i,j} - \frac{\partial S_{\mathrm{nn}}}{\partial x}^{\mathrm{T}}(\xi_{i,j}) \Bigr\|^2 \nonumber \\
    &\quad + c_2 \Bigl\| \lambda_{\mathrm{f},j} + \frac{\partial S_{\mathrm{nn}}}{\partial x_\mathrm{f}}^{\mathrm{T}}(\xi_{i,j}) \Bigr\|^2 \nonumber \\
    &\quad + c_3 \Bigl( -\frac{\partial S_{\mathrm{nn}}}{\partial \tau}(\xi_{i,j}) + H(x_{i,j},\lambda_{i,j}) \Bigr)^2 \Bigr\}. \label{eq:L1}
\end{align}
The first to third terms train the network to reproduce the value of the generating function and the two costates in \eqref{eq:genfun}, and the fourth term trains it to satisfy the HJE evaluated with the costate in the data, all along the trajectories.
Here, $c_1, c_2, c_3 > 0$ are weights.
Training with $\mathcal{L}_1$ alone corresponds to supervised learning similar to Lee's method\cite{lee2023g}.

\subsection{Physics-Informed Unsupervised Learning}
Using a dataset $\mathcal{D}_2$ of $N_2$ points $\xi_k = (x_k, x_{\mathrm{f},k}, \tau_k)$ sampled uniformly from the state space and time domain, we minimize the loss
\begin{equation}
    \mathcal{L}_2 = \frac{c_4}{| \mathcal{D}_2 |} \sum_{\mathcal{D}_2} \Bigl( -\frac{\partial S_{\mathrm{nn}}}{\partial \tau}(\xi_k) + H\Bigl(x_k, \frac{\partial S_{\mathrm{nn}}}{\partial x}^{\mathrm{T}}(\xi_k)\Bigr) \Bigr)^2. \label{eq:L2}
\end{equation}
Since the points in $\mathcal{D}_2$ are obtained without solving for optimal trajectories, training points can be placed uniformly even in regions that the trajectory data do not pass through.
However, since the generating function diverges as $\tau \to 0$ with $x \neq x_\mathrm{f}$, the time-to-go in $\mathcal{D}_2$ is sampled from $\tau \in [\tau_{\mathrm{lo}}, t_\mathrm{f}]$, and the region $\tau < \tau_{\mathrm{lo}}$ is covered by the trajectory data.

\subsection{Hybrid PINNs: Integrated Learning}\label{sec:hybrid}
The proposed method minimizes the sum of the two losses,
\begin{equation}
    \mathcal{L}_{12} = \mathcal{L}_1 + \mathcal{L}_2. \label{eq:L12}
\end{equation}
With $\mathcal{L}_1$ alone, the training points are restricted to the optimal trajectories; therefore, errors arise at points between the trajectories and result in terminal errors of the closed-loop control.
Improving the accuracy requires many optimal trajectories, and it is difficult to specify, through the boundary conditions, which regions the intermediate states pass through.
Adding $\mathcal{L}_2$ allows the network to satisfy the HJE at points between the trajectories as well.

On the other hand, since the HJE \eqref{eq:hje} contains no derivative with respect to $x_\mathrm{f}$, $\mathcal{L}_2$ alone does not single out the generating function among its solutions.
For example, a value function independent of $x_\mathrm{f}$, or a constant function for problems with $H(x, 0) = 0$, also gives $\mathcal{L}_2 = 0$.
In the integrated learning, $\mathcal{L}_1$ supplies the dependence on $x_\mathrm{f}$ through the value of the generating function and the terminal costate $\lambda_\mathrm{f}$, thereby singling out the generating function, while $\mathcal{L}_2$ interpolates between the trajectory data in accordance with the HJE.
The training procedure is summarized in Algorithm~\ref{alg:hybrid}.

\begin{algorithm}[tb]
\caption{Hybrid PINNs for the generating function}
\label{alg:hybrid}
\small
\begin{algorithmic}[1]
\For{$j = 1$ to $M$}
    \State Sample $x_{0,j} \in X_0$, $x_{\mathrm{f},j} \in X_\mathrm{f}$; solve the TPBVP \eqref{eq:hami}
    \State Store $K$ samples of $(x, x_\mathrm{f}, \tau, \lambda, \lambda_\mathrm{f}, S)$ in $\mathcal{D}_1$
\EndFor
\State Sample $N_2$ points $(x, x_\mathrm{f}, \tau)$ with $\tau \ge \tau_{\mathrm{lo}}$ into $\mathcal{D}_2$
\Repeat
    \State Update $S_{\mathrm{nn}}$ by Adam on mini-batches to reduce $\mathcal{L}_{12}$
    \State Every 25 epochs, evaluate the closed-loop terminal error on the validation boundary conditions
\Until{the validation loss does not improve for 500 epochs}
\State \Return the network with the smallest closed-loop terminal error
\end{algorithmic}
\end{algorithm}

\section{Numerical Examples}
In this section, we apply the proposed method to an LQ problem, for which an analytical solution is available, and to two nonlinear examples (a pendulum with air drag and relative motion about a circular orbit), and compare it with supervised learning using the same number of optimal trajectories.

\subsection{Common Settings}
The network has two hidden layers with 64 units each and sigmoid activation functions, and its inputs are normalized by the center and half-width of the training domain.
Adam (learning rate $10^{-3}$) is used for optimization, with mini-batches of 2500 points drawn from each of $\mathcal{D}_1$ and $\mathcal{D}_2$.
The loss weights are common to all problems, $(c_1, c_2, c_3, c_4) = (30, 0.1, 0.01, 0.01)$ (the weight of the $S$ term is 1), and were not tuned for individual problems.
$K = 100$ points are taken from each trajectory, so that $|\mathcal{D}_1| = 100M$, and $\mathcal{D}_2$ consists of $N_2 = 10^5$ points.

The following three conditions are compared:
\begin{itemize}
  \item $\mathcal{L}_1$: $M$ trajectories only ($M = 100, 250, 500, 1000$; also 2000 for the LQ problem);
  \item $\mathcal{L}_{12}$: the same $M$ trajectories and $\mathcal{D}_2$ (proposed method);
  \item $\mathcal{L}_2$: $\mathcal{D}_2$ only.
\end{itemize}
Since $\mathcal{L}_1$ and $\mathcal{L}_{12}$ use the same trajectory data, their difference represents the effect of the HJE residual term.
For each condition, training was performed with three random seeds (for the network initialization and the order of mini-batches).

Training was continued until the loss on the validation trajectory data did not improve for 500 epochs, up to a maximum of 10000 epochs.
After the first 500 epochs, closed-loop control was performed every 25 epochs on 50 validation boundary conditions, and the network with the smallest terminal error was adopted.
These validation boundary conditions were generated separately from those used for evaluation.

For evaluation, 100 boundary conditions $(x_0, x_\mathrm{f})$ were drawn from the uniform distribution over the region obtained by halving the range of each component of the training domain, and the closed-loop system with \eqref{eq:feedback} was integrated by the fourth-order Runge--Kutta method (step size 0.01).
The evaluation metrics are the terminal error $e = \frac{1}{100}\sum \|x(t_\mathrm{f}) - x_\mathrm{f}\|$ and the average of the ratio $J/J^*$, where $J^*$ is the optimal cost obtained with bvp4c.
Since $J$ is the cost of the trajectory actually realized, $J/J^*$ can be less than 1 when the terminal error is large.

\subsection{LQ Problem}
Consider the problem with $\dot{x} = Ax + Bu$ and $L = \frac{1}{2}(x^{\mathrm{T}}Qx + u^{\mathrm{T}}Ru)$, where
\begin{gather}
    A = \begin{pmatrix} 1 & 0 \\ 0 & -10 \end{pmatrix}, \quad
    B = \begin{pmatrix} 1 & 2 \\ 3 & 4 \end{pmatrix}, \nonumber \\
    Q = \begin{pmatrix} 4 & 2 \\ 2 & 6 \end{pmatrix}, \quad
    R = I.
\end{gather}
The optimal input is $u^* = -R^{-1}B^{\mathrm{T}}\lambda$.
The training domain was $X_0 = X_\mathrm{f} = [-1,1]^2$, with $t_\mathrm{f} = 1$ and $\tau_{\mathrm{lo}} = 0.05$.
In this problem, the canonical equations \eqref{eq:hami} are linear; partitioning their state transition matrix $\Phi(\tau) = \exp(M\tau)$, with $M = \begin{psmallmatrix} A & -BR^{-1}B^{\mathrm{T}} \\ -Q & -A^{\mathrm{T}} \end{psmallmatrix}$, into $n \times n$ blocks $\Phi_{11}$ and $\Phi_{12}$, the analytical costate is obtained as $\lambda = \Phi_{12}^{-1}(\tau)\,(x_\mathrm{f} - \Phi_{11}(\tau)\,x)$.
We therefore also evaluated the relative error of the learned costate $\partial S_{\mathrm{nn}}/\partial x$ with respect to the analytical solution (median over points in the domain).

\subsection{Pendulum with Air Drag}
With the state $x = (\theta, \dot\theta)$, consider the problem
\begin{gather}
    \dot{x}_1 = x_2, \nonumber \\
    \dot{x}_2 = -\frac{g}{l}\sin x_1 - \frac{\mu}{ml^2} x_2|x_2| + \frac{1}{ml^2}u, \\
    L = \frac{1}{2}(x_1^2 + x_2^2 + u^2) \nonumber
\end{gather}
with $m = l = 1$, $g = 9.81$, and $\mu = 1$.
This system has the nonlinearity due to gravity and the quadratic air drag.
The training domain was $\theta \in [-\pi/2, \pi/2]$ and $\dot\theta \in [-1, 1]$ (for both $x_0$ and $x_\mathrm{f}$), with $t_\mathrm{f} = 1$ and $\tau_{\mathrm{lo}} = 0.1$.

\subsection{Nonlinear Relative Motion about a Circular Orbit}
Consider the in-plane relative motion of a chaser with respect to a target in a frame rotating with angular velocity $\omega$ along a circular orbit of radius $R$\cite{park2006rendezvous}.
Nondimensionalizing length by $R$ and time by $1/\omega$, and taking the state $x = (x, y, \dot{x}, \dot{y})$ ($x$: radial, $y$: along-track) and the thrust acceleration $u \in \mathbb{R}^2$ as the input, the equations of motion are
\begin{gather}
    \ddot{x} - 2\dot{y} + (1 + x)\Bigl(\frac{1}{r^3} - 1\Bigr) = u_x, \nonumber \\
    \ddot{y} + 2\dot{x} + y\Bigl(\frac{1}{r^3} - 1\Bigr) = u_y, \\
    r = \sqrt{(1+x)^2 + y^2}. \nonumber
\end{gather}
The cost function is $L = \frac{1}{2}\|u\|^2$, and the optimal input is $u^* = -(\lambda_3, \lambda_4)$.
Linearization about the origin yields the Clohessy--Wiltshire (CW) equations\cite{clohessy1960terminal}, whose generating function can be obtained analytically.
The training domain was $\pm 0.35$ for the initial position, $\pm 0.175$ for the initial velocity, $\pm 0.35$ for the terminal position, and zero terminal velocity, with $t_\mathrm{f} = 2$ (about one-third of an orbit).
The velocity range of $\mathcal{D}_2$ was set to $\pm 0.5$ to cover the velocities along the optimal trajectories, and $\tau_{\mathrm{lo}} = 0.4$.

For comparison, closed-loop control using the gradient of the CW generating function in \eqref{eq:feedback} (hereafter, CW control) was evaluated with the nonlinear equations of motion.
The CW generating function is the exact solution of the linearized problem and corresponds to truncating the Taylor expansion of the generating function at the second order.
The CW control is a linear state feedback whose gain diverges as $\tau \to 0$.
Consequently, it cancels the error with large inputs just before the terminal time, and the terminal error is almost zero even with the nonlinear equations of motion.
We therefore compare the proposed method with the CW control in terms of $J/J^*$.

\subsection{Results}
\begin{figure*}[t]
\centering
\subfloat[LQ]{\includegraphics[width=0.32\textwidth]{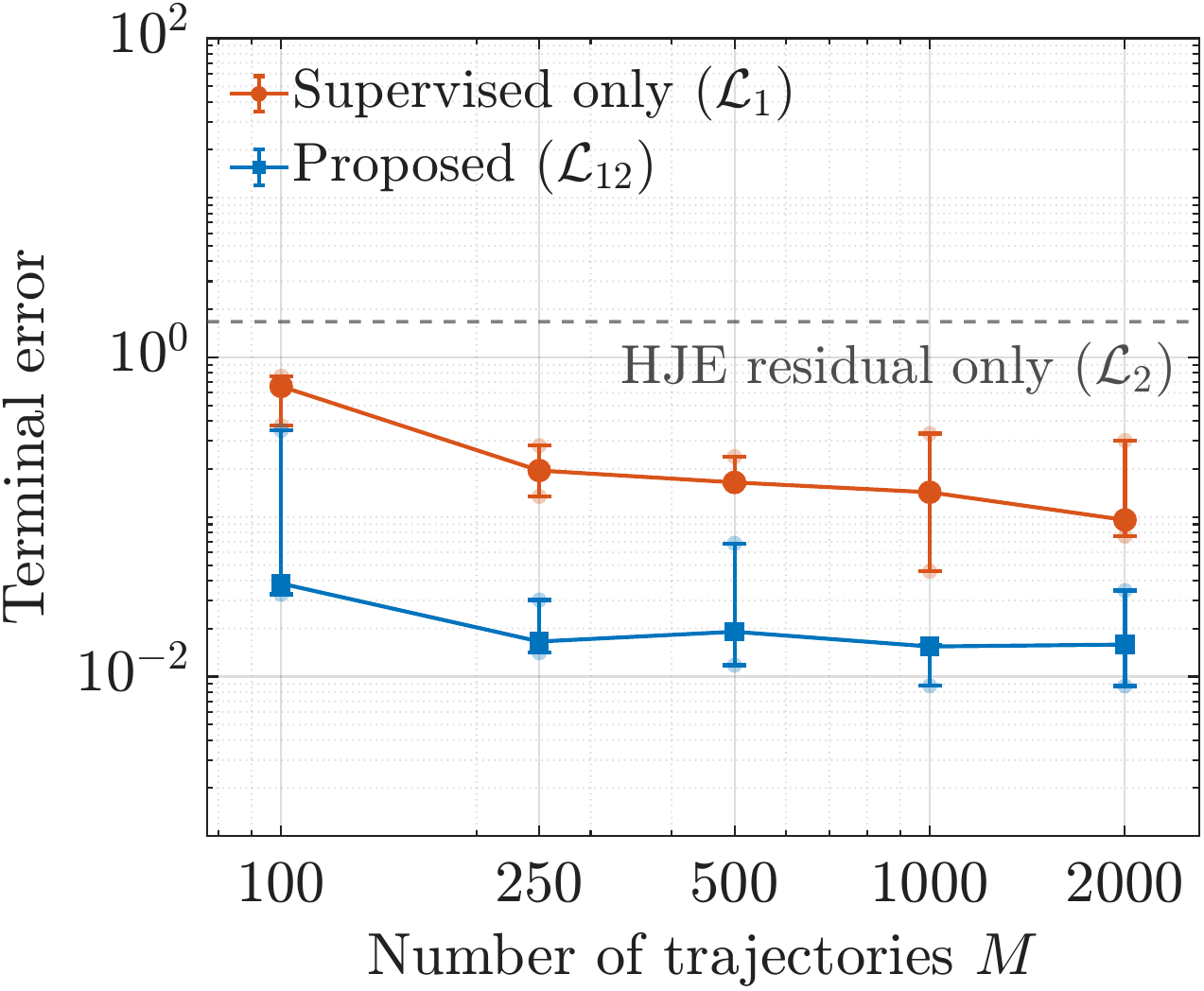}}\hfill
\subfloat[Pendulum]{\includegraphics[width=0.32\textwidth]{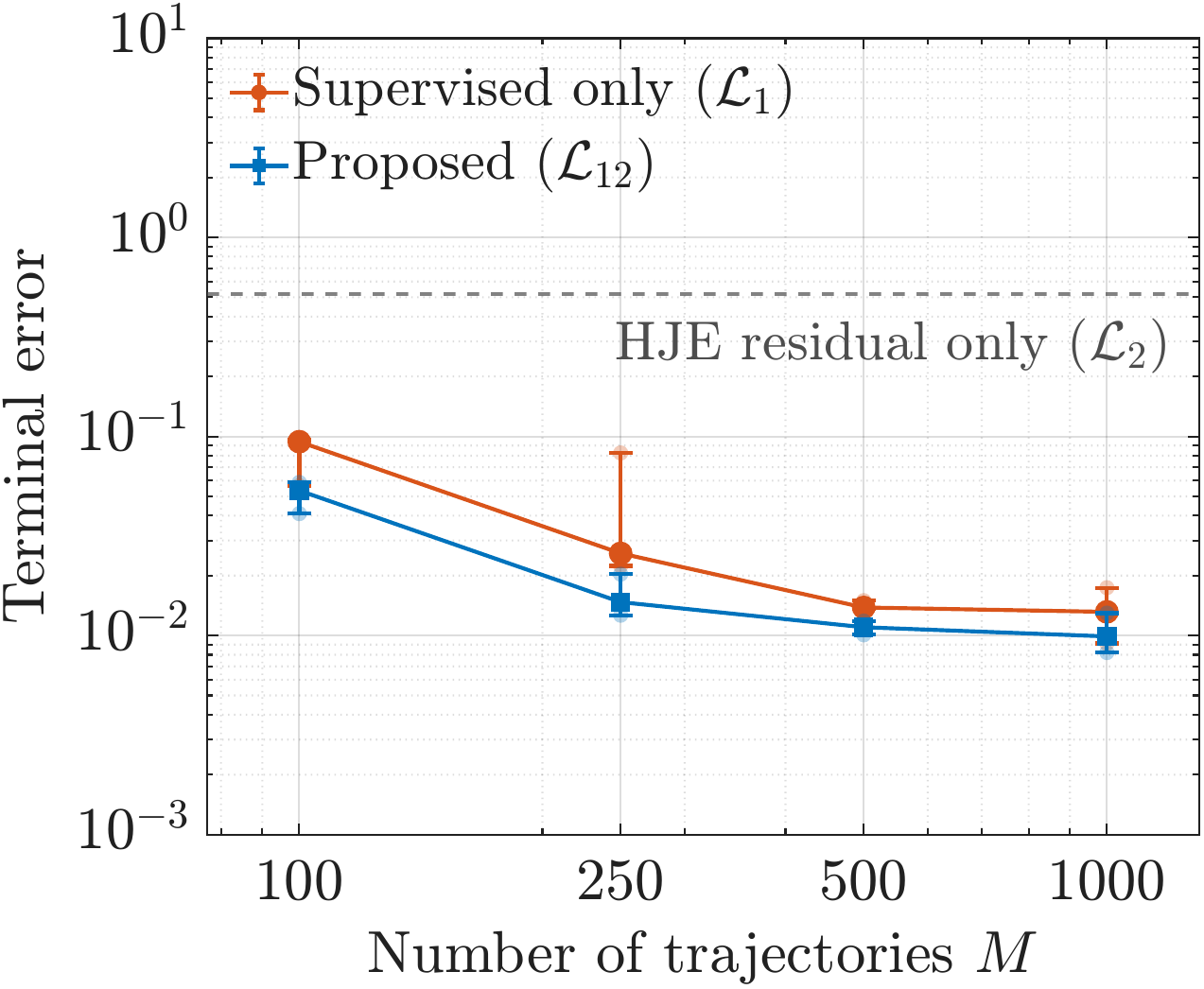}}\hfill
\subfloat[Relative motion]{\includegraphics[width=0.32\textwidth]{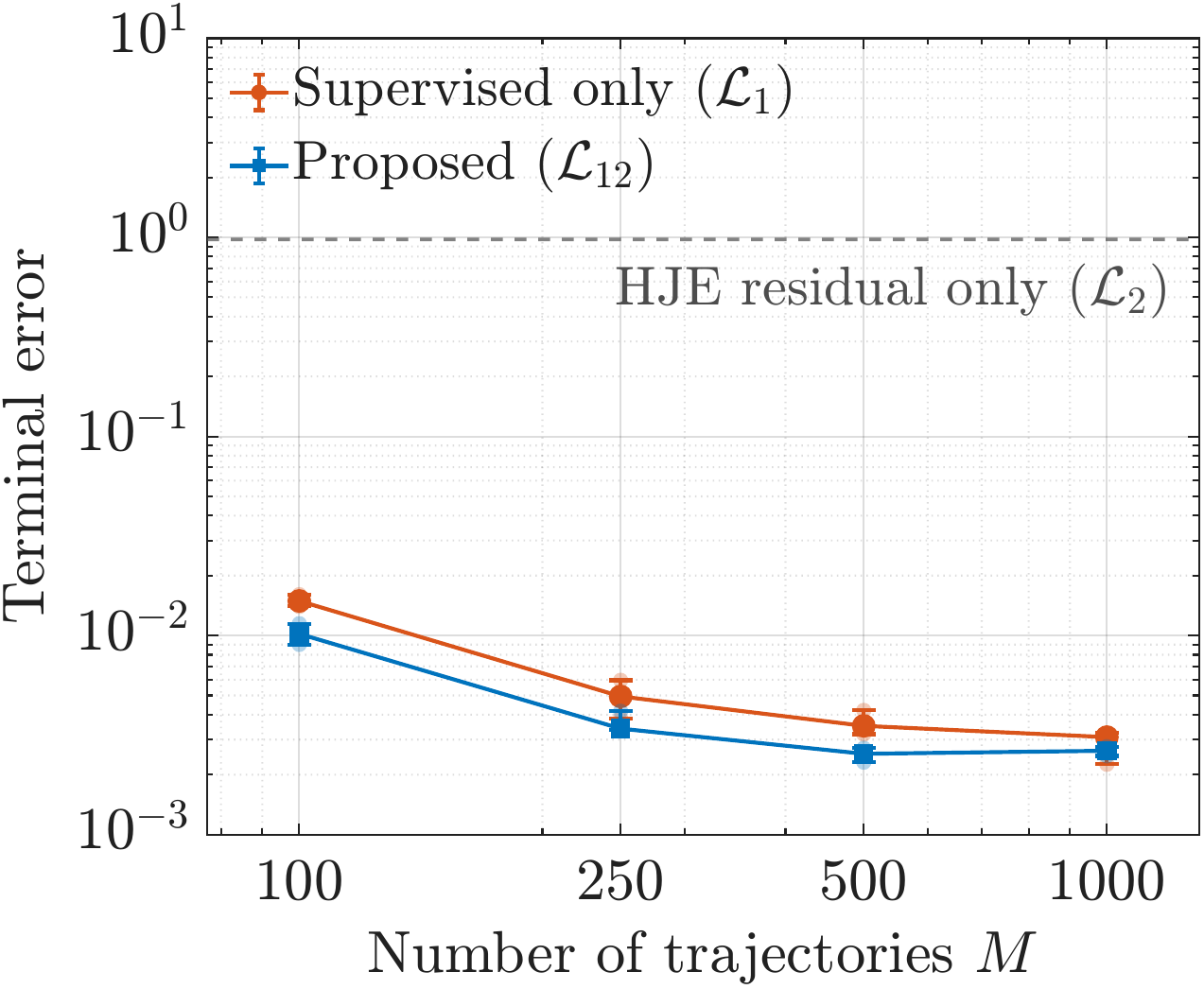}}
\caption{Terminal error versus the number of trajectories $M$. Markers show the median over three random seeds, error bars show the minimum and maximum, light markers show the value for each seed, and dashed lines show the median for $\mathcal{L}_2$ only.}
\label{fig:lc}
\end{figure*}

Table~\ref{tab:results} lists the terminal error and $J/J^*$, and Fig.~\ref{fig:lc} shows the terminal error versus the number of trajectories.

\begin{table*}[t]
\centering
\caption{Evaluation results. The terminal error is the median over three random seeds (maximum in parentheses), and $J/J^*$ is the median.}
\label{tab:results}
\begin{tabular}{llcccc}
\toprule
 & & \multicolumn{2}{c}{Terminal error $e$} & \multicolumn{2}{c}{$J/J^*$} \\
\cmidrule(lr){3-4}\cmidrule(lr){5-6}
Problem & $M$ & $\mathcal{L}_1$ & $\mathcal{L}_{12}$ (proposed) & $\mathcal{L}_1$ & $\mathcal{L}_{12}$ (proposed) \\
\midrule
LQ & 100 & 0.66 (0.76) & \textbf{0.038} (0.35) & 2.241 & 1.006 \\
 & 250 & 0.20 (0.28) & \textbf{0.017} (0.030) & 1.244 & 1.007 \\
 & 500 & 0.16 (0.24) & \textbf{0.019} (0.068) & 1.161 & 1.031 \\
 & 1000 & 0.14 (0.33) & \textbf{0.015} (0.016) & 1.051 & 1.006 \\
 & 2000 & 0.096 (0.30) & \textbf{0.016} (0.035) & 1.107 & 1.000 \\
 & \multicolumn{5}{l}{$\mathcal{L}_2$ only: $e = 1.7$ (1.9)} \\
\midrule
Pendulum & 100 & 0.094 (0.096) & \textbf{0.053} (0.059) & 1.067 & 1.098 \\
 & 250 & 0.026 (0.083) & \textbf{0.015} (0.020) & 1.060 & 1.030 \\
 & 500 & 0.014 (0.015) & \textbf{0.011} (0.012) & 1.039 & 1.024 \\
 & 1000 & 0.013 (0.017) & \textbf{0.0099} (0.013) & 1.025 & 1.021 \\
 & \multicolumn{5}{l}{$\mathcal{L}_2$ only: $e = 0.52$ (0.52)} \\
\midrule
Relative motion & 100 & 0.015 (0.016) & \textbf{0.010} (0.011) & 1.022 & 1.009 \\
 & 250 & 0.0049 (0.0060) & \textbf{0.0034} (0.0042) & 1.005 & 1.001 \\
 & 500 & 0.0035 (0.0042) & \textbf{0.0025} (0.0027) & 0.999 & 0.998 \\
 & 1000 & 0.0031 (0.0032) & \textbf{0.0026} (0.0028) & 1.000 & 0.998 \\
 & \multicolumn{5}{l}{$\mathcal{L}_2$ only: $e = 0.98$ (0.98)} \\
 & \multicolumn{5}{l}{CW control: $e = 9 \times 10^{-7}$, $J/J^* = 1.023$ (mean over the evaluation set; maximum 1.169)} \\
\bottomrule
\end{tabular}
\end{table*}

\paragraph{Effect of the HJE residual}
In all three examples, with the same number of trajectories, the median terminal error of $\mathcal{L}_{12}$ was smaller than or equal to that of $\mathcal{L}_1$.
The difference was largest in the LQ problem: $\mathcal{L}_{12}$ reached $e \approx 0.02$ for $M \ge 250$, whereas $\mathcal{L}_1$ remained at $e \approx 0.1$ even for $M = 2000$ (the terminal error was reduced by a factor of 6--17).
The median relative error of the costate with respect to the analytical solution was also 0.012--0.035 for $\mathcal{L}_{12}$, compared with 0.11--0.15 for $\mathcal{L}_1$, indicating that the accuracy of the learned generating function itself was improved.
In the two nonlinear examples, the terminal error was reduced by a factor of 1.2--1.8, and the difference decreased as the number of trajectories increased.
That is, the effect of the HJE residual is larger when fewer optimal trajectories are available and the gaps between the trajectories need to be filled.
In addition, as shown by the error bars, $\mathcal{L}_{12}$ also exhibited smaller variation across random seeds.
The exception is one seed of the LQ problem with $M = 100$ ($e = 0.35$), which approached the $\mathcal{L}_2$-only solution described below in the early stage of training and was terminated by early stopping while escaping from it.

\begin{figure*}[t]
\centering
\subfloat[LQ ($M = 250$)]{\includegraphics[width=0.42\textwidth]{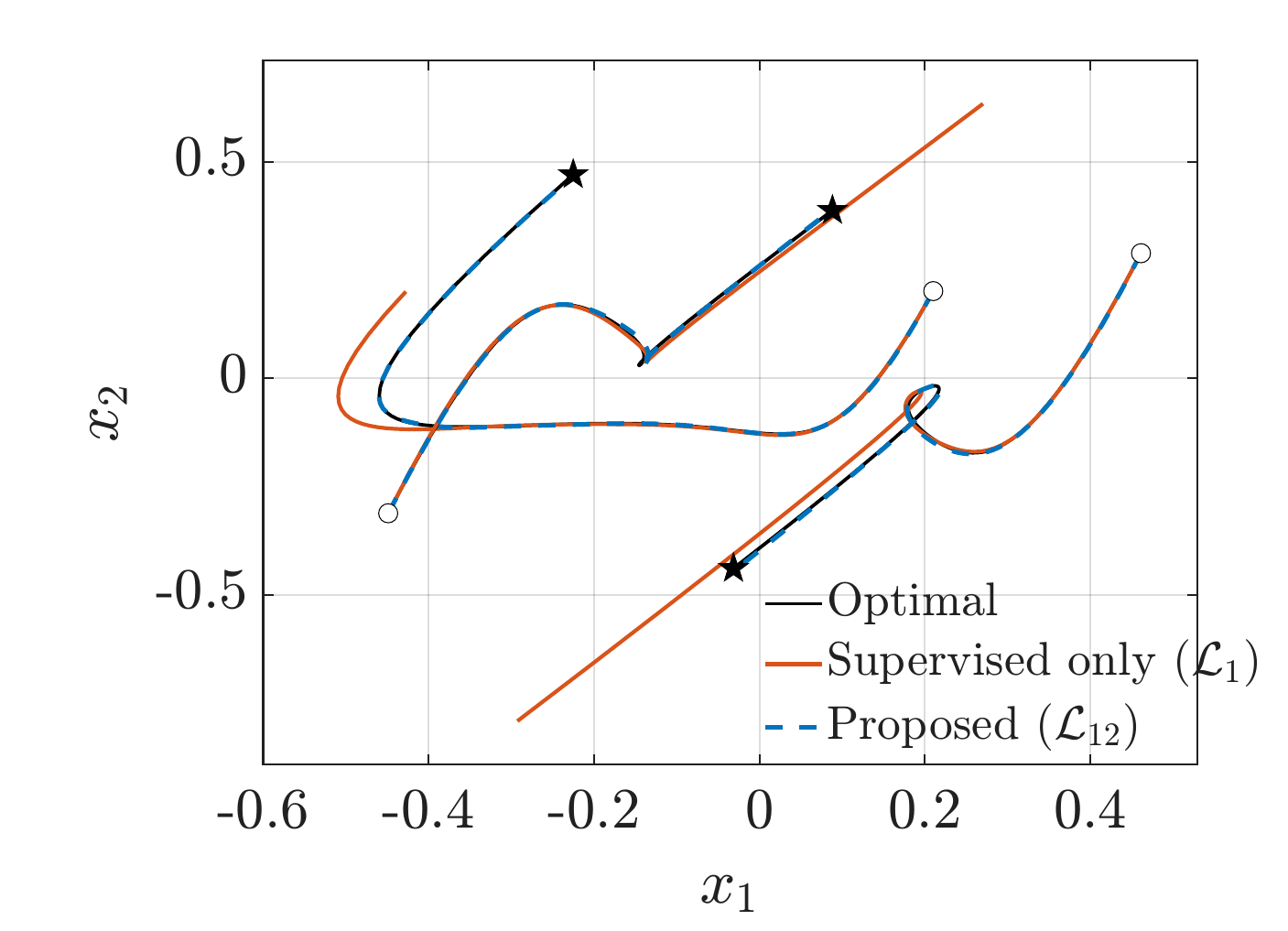}}\hspace{0.06\textwidth}
\subfloat[Pendulum ($M = 100$)]{\includegraphics[width=0.42\textwidth]{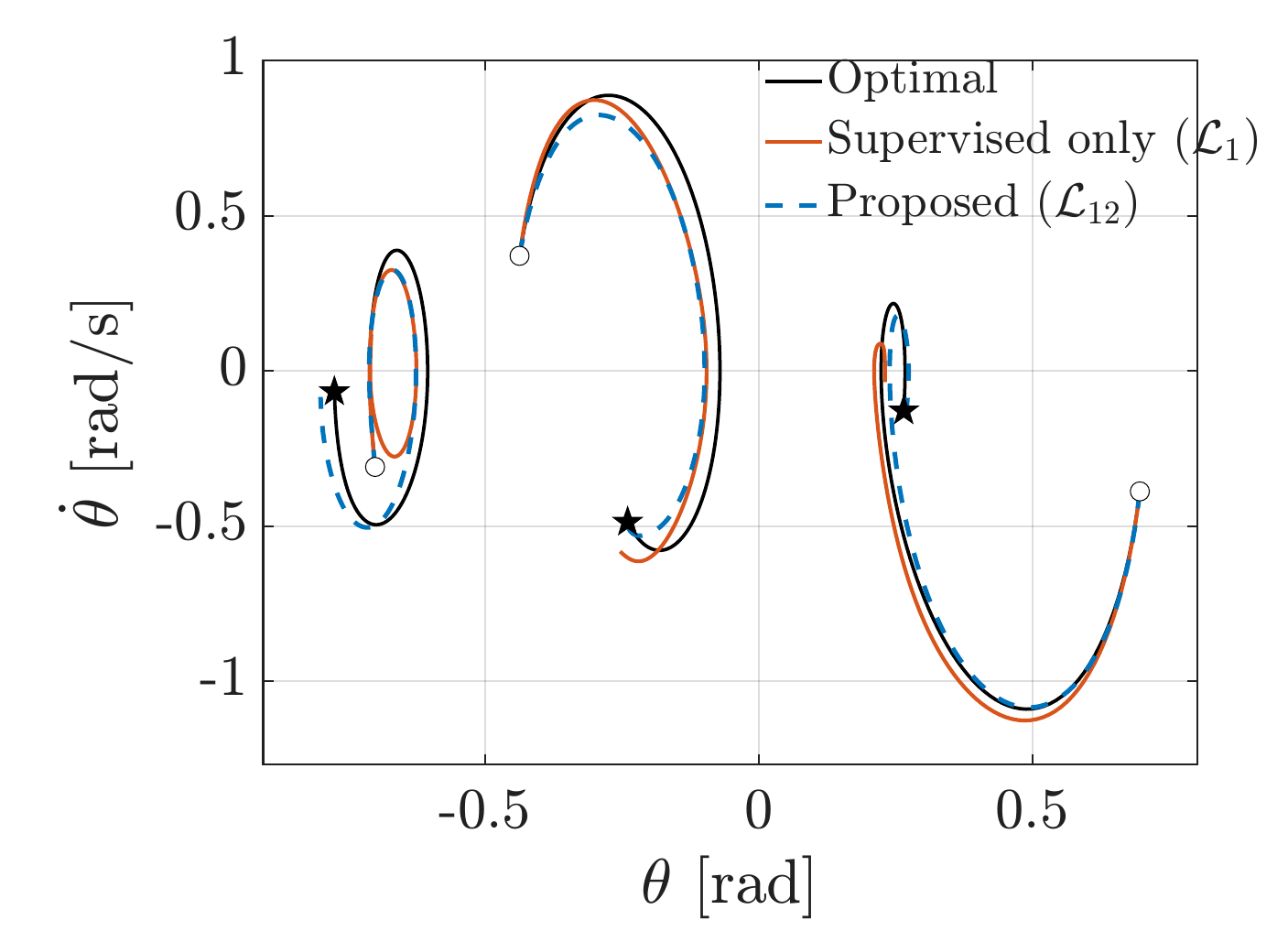}}
\caption{Examples of the closed-loop trajectories of $\mathcal{L}_1$ and $\mathcal{L}_{12}$ trained with the same number of trajectories (the network with the median terminal error among three random seeds). Circles and stars denote the initial and target states, respectively.}
\label{fig:cmp_multi}
\end{figure*}

Figure~\ref{fig:cmp_multi} shows examples of the closed-loop trajectories of $\mathcal{L}_1$ and $\mathcal{L}_{12}$ trained with the same number of trajectories.
In the LQ problem ($M = 250$), the trajectories of $\mathcal{L}_{12}$ overlap the optimal trajectories for all three boundary conditions, whereas those of $\mathcal{L}_1$ overshoot the target state (the terminal errors are 0.44, 0.34, and 0.31 for $\mathcal{L}_1$ and 0.009, 0.007, and 0.006 for $\mathcal{L}_{12}$).
The terminal errors of $\mathcal{L}_1$ for these boundary conditions correspond to the 76th--91st percentiles of the evaluation set; that is, they are examples on the large-error side of $\mathcal{L}_1$.
In the pendulum ($M = 100$), the trajectories of $\mathcal{L}_1$ deviate from the optimal trajectories near the terminal time (the terminal errors are 0.20, 0.099, and 0.096 for $\mathcal{L}_1$ and 0.030, 0.005, and 0.014 for $\mathcal{L}_{12}$; the 54th--93rd percentiles for $\mathcal{L}_1$).
In terms of the terminal error for each boundary condition, $\mathcal{L}_{12}$ reduces not only the mean but also the large errors.
For example, at $M = 250$, the 90th percentile of the terminal error over boundary conditions (100 evaluation boundary conditions $\times$ three seeds) was 0.039 for $\mathcal{L}_{12}$ versus 0.43 for $\mathcal{L}_1$ in the LQ problem, and 0.032 versus 0.10 in the pendulum.

\begin{figure*}[t]
\centering
\subfloat[$\mathcal{L}_1$]{\includegraphics[width=0.36\textwidth]{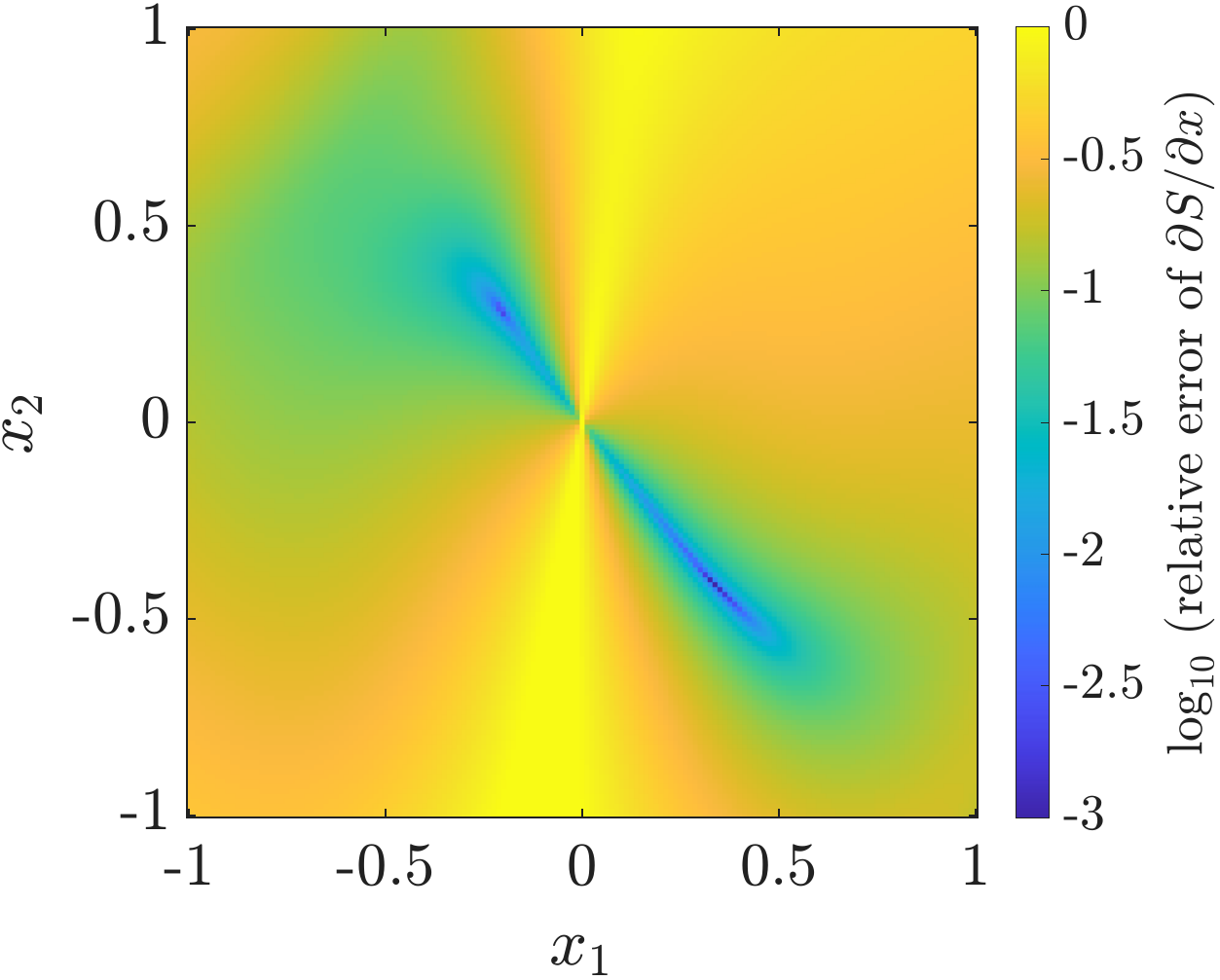}}\hspace{0.06\textwidth}
\subfloat[$\mathcal{L}_{12}$ (proposed)]{\includegraphics[width=0.36\textwidth]{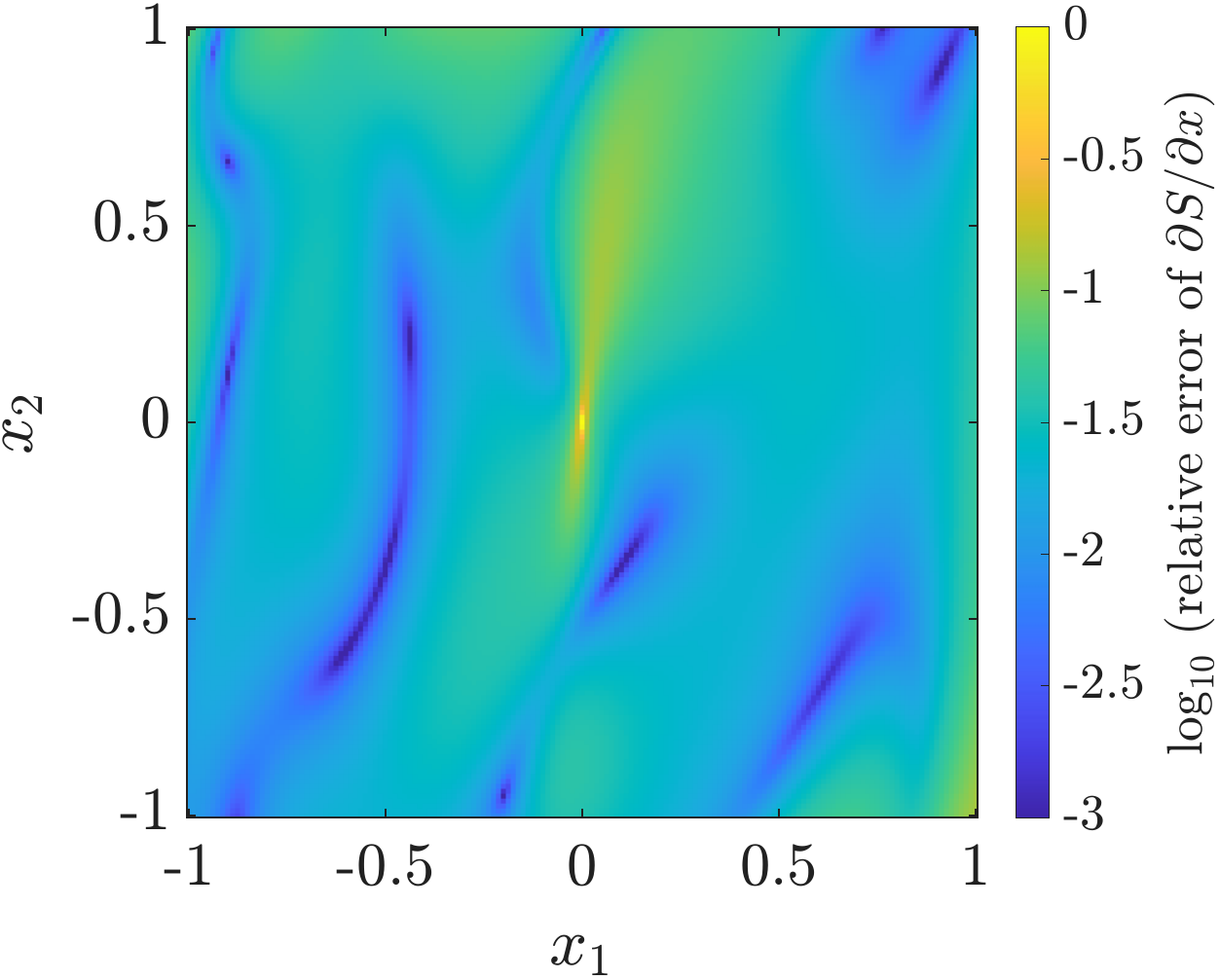}}
\caption{Relative error of the costate $\partial S_\mathrm{nn}/\partial x$ with respect to the analytical solution in the LQ problem ($M = 250$) on the cross-section $x_\mathrm{f} = 0$, $\tau = 0.5$ (the network with the median terminal error among three random seeds).}
\label{fig:costate_map}
\end{figure*}

To examine the accuracy of the learned generating function itself, Fig.~\ref{fig:costate_map} shows the relative error of $\partial S_\mathrm{nn}/\partial x$ with respect to the analytical solution on the cross-section with the target state $x_\mathrm{f} = 0$ and the time-to-go $\tau = 0.5$ in the LQ problem ($M = 250$).
For $\mathcal{L}_1$, the relative error is small only in a band through the origin and is about 0.1--1 elsewhere.
This band corresponds to the direction along which the training trajectories with target states near 0 pass at a time-to-go of around 0.5.
In contrast, for $\mathcal{L}_{12}$, the relative error is about 0.01--0.03 over almost the entire region (the medians on the cross-section are 0.23 and 0.023, respectively).

\paragraph{Training with $\mathcal{L}_2$ only}
With $\mathcal{L}_2$ alone, the terminal error was 0.5 or larger in all three examples, and the generating function could not be learned.
In the relative motion, $H(x, 0) = 0$ holds, and the input was almost zero ($J/J^* \approx 0$), corresponding to the constant solution discussed in Section~\ref{sec:hybrid}.
In the pendulum as well, $J/J^* = 0.18$; that is, the network produced small inputs that do not steer the state toward the target state.
These results are consistent with the discussion in Section~\ref{sec:hybrid} that the HJE alone does not determine the dependence on $x_\mathrm{f}$.

\begin{figure*}[t]
\centering
\subfloat[Pendulum (phase plane)]{\includegraphics[width=0.42\textwidth]{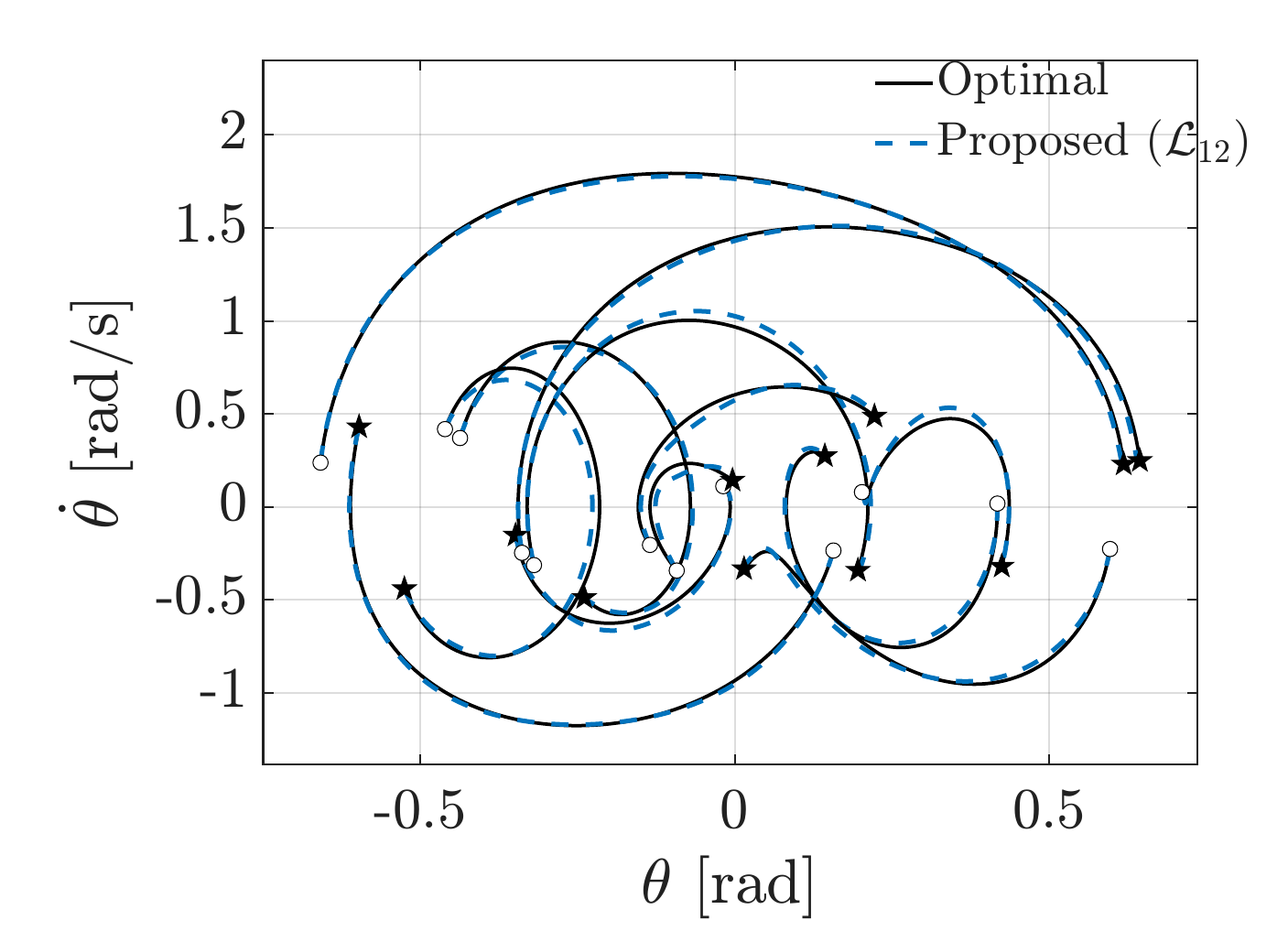}}\hspace{0.06\textwidth}
\subfloat[Relative motion (in-plane position)]{\includegraphics[width=0.42\textwidth]{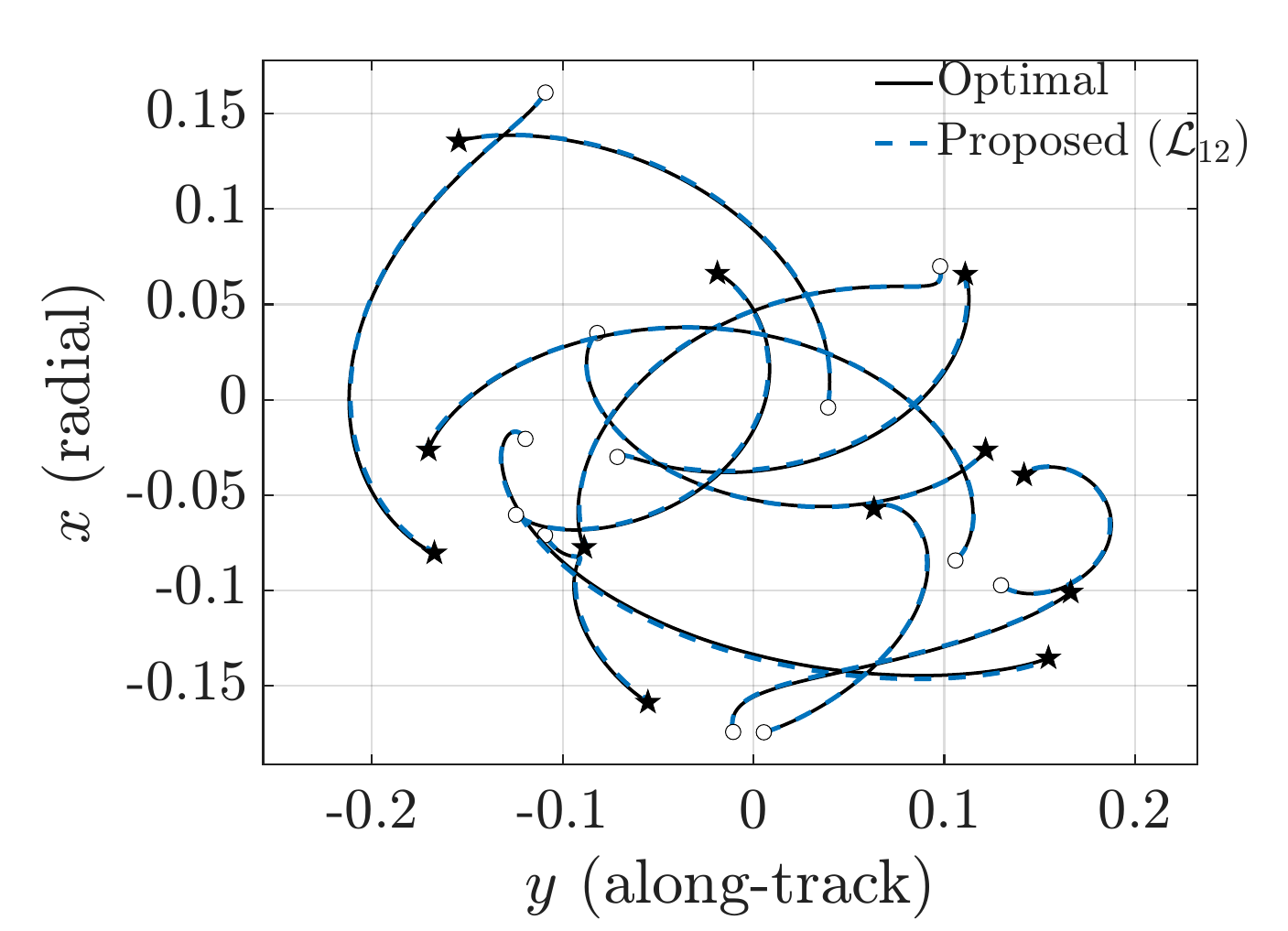}}
\caption{Closed-loop trajectories for 12 boundary conditions generated by a single trained network ($\mathcal{L}_{12}$, $M = 1000$) and the optimal trajectories. Circles and stars denote the initial and target states, respectively.}
\label{fig:multi}
\end{figure*}

\paragraph{Trajectories for arbitrary boundary conditions}
Figure~\ref{fig:multi} shows the closed-loop trajectories generated by a single trained network ($\mathcal{L}_{12}$, $M = 1000$), together with the optimal trajectories, for 12 of the evaluation boundary conditions.
For all pairs of initial and target states, the same network yields trajectories that nearly coincide with the optimal ones (the mean terminal errors over the 12 boundary conditions are 0.0073 for the pendulum and 0.0030 for the relative motion).
No retraining is required for each boundary condition; it suffices to give the target state as an input.

\begin{figure}[t]
\centering
\includegraphics[width=0.7\columnwidth]{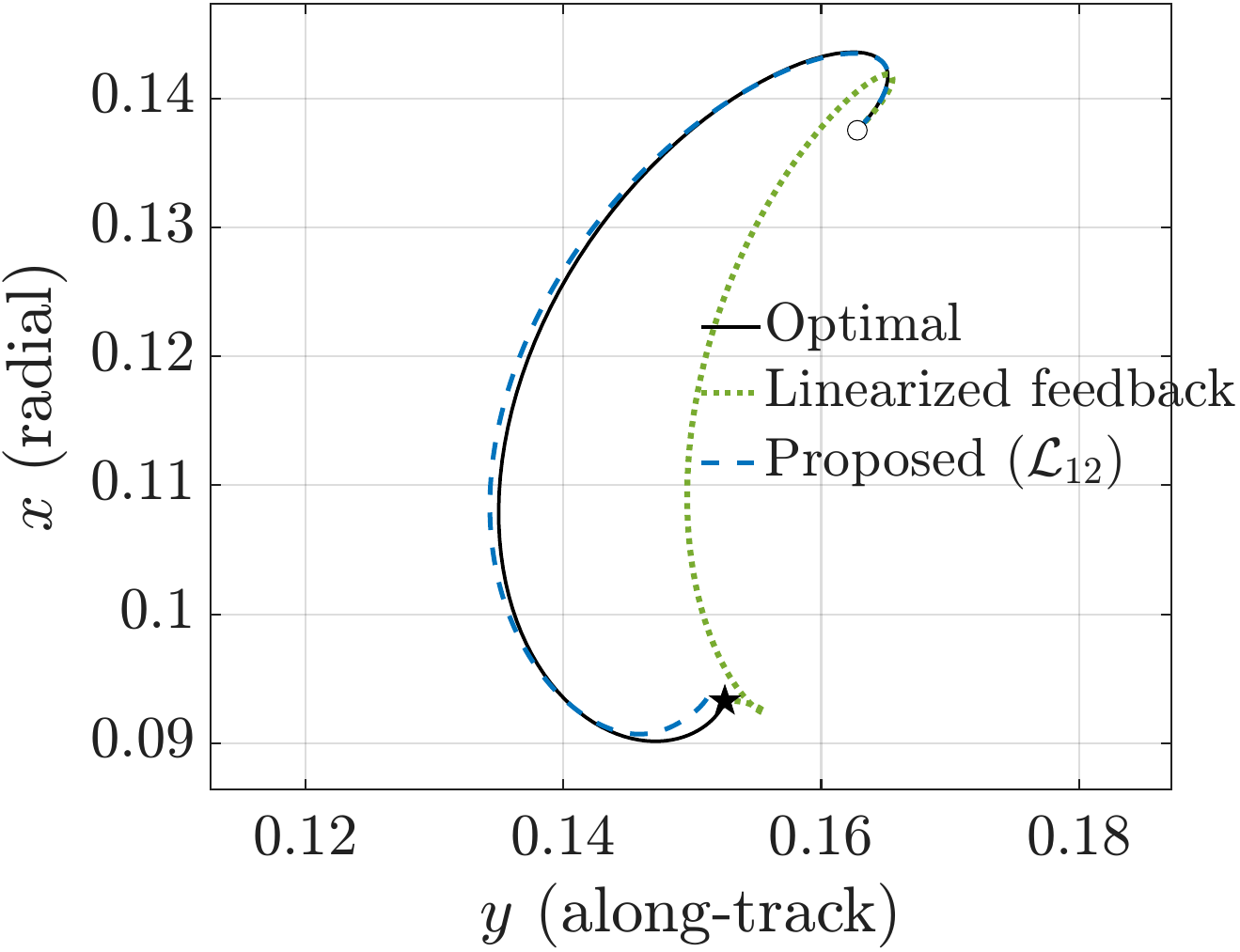}
\caption{In-plane trajectories of the relative motion with the CW control (linearized feedback) and $\mathcal{L}_{12}$ ($M = 1000$).}
\label{fig:traj_relorbit}
\end{figure}

\paragraph{Comparison with linearization}
In the relative motion, the mean $J/J^*$ of the CW control over the evaluation set was 1.023 (maximum 1.169), whereas that of $\mathcal{L}_{12}$ was at most 1.001 for $M \ge 250$.
Figure~\ref{fig:traj_relorbit} shows the trajectories for a boundary condition for which $J/J^*$ of the CW control is close to its mean over the evaluation set.
The CW control follows a path different from the optimal trajectory, whereas the trajectory obtained with the learned generating function nearly coincides with the optimal one.


\subsection{Sensitivity to the Loss Weights}
To examine the influence of the choice of loss weights, we compared our weights with the case in which each term is normalized by the variance of its target values and all weights are set to 1.
Table~\ref{tab:weights} shows the results of training $\mathcal{L}_1$ and $\mathcal{L}_{12}$ with $M = 250$ for the LQ problem and the pendulum, using two random seeds and up to 3000 epochs.
The terminal error changes by up to a factor of about three depending on the weights; however, for both choices, the terminal error of $\mathcal{L}_{12}$ is smaller than that of $\mathcal{L}_1$, and thus the conclusion does not depend on the choice of weights.

\begin{table}[tb]
\centering
\caption{Choice of loss weights and terminal error ($M = 250$, mean over two random seeds, up to 3000 epochs).}
\label{tab:weights}
\begin{tabular}{llcc}
\toprule
Problem & Condition & Our weights & Variance-normalized \\
\midrule
LQ & $\mathcal{L}_1$ & 0.59 & 1.22 \\
 & $\mathcal{L}_{12}$ & \textbf{0.031} & \textbf{0.090} \\
Pendulum & $\mathcal{L}_1$ & 0.034 & 0.019 \\
 & $\mathcal{L}_{12}$ & \textbf{0.020} & \textbf{0.016} \\
\bottomrule
\end{tabular}
\end{table}

\subsection{Computation Time for Control}
In our examples, generating one optimal trajectory for the training data took 0.15--0.37\,s (MATLAB bvp4c, single CPU thread).
Training with $\mathcal{L}_{12}$ takes several times longer than with $\mathcal{L}_1$ because of $\mathcal{D}_2$; however, training is performed only once offline, and its duration depends on the implementation and the computer.
Table~\ref{tab:online} compares the computation time for using the learned generating function in control with that for solving the TPBVP with bvp4c for each boundary condition.
Computing one input with the learned generating function takes about 40--80\,$\mu$s, and even computing an entire closed-loop trajectory takes only 14--30\,ms.
In contrast, solving the TPBVP with bvp4c takes about 0.3--0.4\,s per solution, i.e., more than 4000 times longer than computing one input.
Furthermore, since the bvp4c solution is an open-loop trajectory, it must be recomputed whenever disturbances occur or the target state changes.
The learned generating function, used as the feedback law \eqref{eq:feedback}, computes the input directly from the current state and the target state at each time, and thus requires no additional computation in such cases.

\begin{table}[tb]
\centering
\caption{Computation time for control (single CPU thread). The bvp4c values are medians over 30 evaluation boundary conditions (all converged).}
\label{tab:online}
\begin{tabular}{lccc}
\toprule
 & LQ & Pendulum & Rel.\ motion \\
\midrule
One input [$\mu$s] & 77 & 37 & 45 \\
One closed-loop trajectory [ms] & 14 & 14 & 30 \\
One TPBVP with bvp4c [ms] & 337 & 429 & 294 \\
\bottomrule
\end{tabular}
\end{table}

\section{Conclusion}
This paper proposed a method that applies the Hybrid PINNs framework to learning the generating function of optimal control problems by integrating supervised learning based on optimal trajectory data with unsupervised learning based on the HJE residual.
In the proposed method, the dependence on the target state, which the HJE residual alone cannot determine, is supplied by the trajectory data, and the regions between the trajectory data are filled by the HJE residual.
In comparisons with supervised learning using the same number of optimal trajectories on three examples---an LQ problem, a pendulum with air drag, and nonlinear relative motion about a circular orbit---we showed that the proposed method reduces the terminal error by factors of 6--17 in the LQ problem and 1.2--1.8 in the two nonlinear examples.
In the relative motion, the proposed method provided control closer to optimal than the control based on the generating function of the linearized problem.
Computing an input with the learned generating function takes less than 100\,$\mu$s, providing optimal feedback control in less than 1/4000 of the time required to solve the TPBVP for each boundary condition.

\section*{Acknowledgment}
This work was supported by JSPS KAKENHI Grant Number JP23K20946.

\bibliographystyle{IEEEtran}
\bibliography{reflist}

\end{document}